\documentclass[10pt]{amsart}
\usepackage{amscd,amsthm,amssymb,amsfonts,amsmath,euscript, stmaryrd}
\usepackage{mathrsfs,mathtools}
\usepackage{comment}
\usepackage{color}
\usepackage{xcolor}

\theoremstyle{plain}
\newtheorem{thm}{Theorem}[section]

\newtheorem{lemma}[thm]{Lemma}
\newtheorem{prop}[thm]{Proposition}
\newtheorem{cor}[thm]{Corollary}

\theoremstyle{definition}
\newtheorem{defn}[thm]{Definition}
\newtheorem{eg}[thm]{Example}

\newtheorem{remark}[thm]{Remark}
\newtheorem*{thank}{{\bf Acknowledgments}}
\newcommand{\nc}{\newcommand}

\def\makeop#1{\expandafter\def\csname#1\endcsname
  {\mathop{\rm #1}\nolimits}\ignorespaces}
\makeop{Hom}   \makeop{End}   \makeop{Aut}   \makeop{Isom}  \makeop{Pic} 
\makeop{Gal}   \makeop{ord}   \makeop{Char}  \makeop{Div}   \makeop{Lie} 
\makeop{PGL}   \makeop{Corr}  \makeop{PSL}   \makeop{sgn}   \makeop{Spf}
\makeop{Spec}  \makeop{Tr}    \makeop{Nr}    \makeop{Fr}    \makeop{disc}
\makeop{Proj}  \makeop{supp}  \makeop{ker}   \makeop{im}    \makeop{dom}
\makeop{coker} \makeop{Stab}  \makeop{SO}    \makeop{SL}    \makeop{SL}
\makeop{Cl}    \makeop{cond}  \makeop{Br}    \makeop{inv}   \makeop{rank}
\makeop{id}    \makeop{Fil}   \makeop{Frac}  \makeop{GL}    \makeop{SU}
\makeop{Nrd}   \makeop{Sp}    \makeop{Tr}    \makeop{Trd}   \makeop{diag}
\makeop{Res}   \makeop{ind}   \makeop{depth} \makeop{Tr}    \makeop{st}
\makeop{Ad}    \makeop{Int}   \makeop{tr}    \makeop{Sym}
   \makeop{can}
\makeop{length}\makeop{SO}    \makeop{torsion} \makeop{GSp} \makeop{Ker}
\makeop{Adm}   \makeop{Mat}
\makeop{Q-isog}
\makeop{rad}
\makeop{Ind}
\makeop{bas}

\DeclareMathOperator{\Sim}{sim}

\DeclareMathOperator{\GU}{GU}
\DeclareMathOperator{\K}{K}

\def\makebb#1{\expandafter\def
  \csname bb#1\endcsname{{\mathbb{#1}}}\ignorespaces}
\def\makebf#1{\expandafter\def\csname bf#1\endcsname{{\bf
      #1}}\ignorespaces} 
\def\makegr#1{\expandafter\def
  \csname gr#1\endcsname{{\mathfrak{#1}}}\ignorespaces}
\def\makescr#1{\expandafter\def
  \csname scr#1\endcsname{{\EuScript{#1}}}\ignorespaces}
\def\makecal#1{\expandafter\def\csname cal#1\endcsname{{\mathcal
      #1}}\ignorespaces} 

\def\doLetters#1{#1A #1B #1C #1D #1E #1F #1G #1H #1I #1J #1K #1L #1M
                 #1N #1O #1P #1Q #1R #1S #1T #1U #1V #1W #1X #1Y #1Z}
\def\doletters#1{#1a #1b #1c #1d #1e #1f #1g #1h #1i #1j #1k #1l #1m
                 #1n #1o #1p #1q #1r #1s #1t #1u #1v #1w #1x #1y #1z}
\doLetters\makebb   \doLetters\makecal  \doLetters\makebf
\doLetters\makescr 
\doletters\makebf   \doLetters\makegr   \doletters\makegr

\def\Gm{{{\bbG}_{\rm m}}}   

\normalsize

\makeop{Bl}

\def\Sh{{\rm Sh}}

\newcommand{\Z}{\mathbb Z}
\newcommand{\Q}{\mathbb Q}
\newcommand{\R}{\mathbb R}
\newcommand{\C}{\mathbb C}

\newcommand{\A}{\mathbb A}    
\renewcommand{\O}{O} 

\newcommand{\N}{{\rm N}}

\newcommand{\<}{\langle}   
\renewcommand{\>}{\rangle} 

\nc{\embed}{\hookrightarrow}

\nc{\ol}{\overline}
\nc{\wt}{\widetilde}
\nc{\opp}{\mathrm{opp}}

\def\der{{\rm der}}
\def\wh{\widehat}

\makeop{Ram}
\makeop{Rep}

\begin{document}
\numberwithin{equation}{section}


\title[Components of unitary Shimura varieties]{Components of complex unitary Shimura varieties associated with CM fields}
 \author{Yasuhiro Terakado}
\address{
(Terakado) Faculty of Education,
Teikyo University
\\
359 Otsuka
\\
Hachioji-shi, Tokyo, Japan, 192-0395}
\email{terakado.yasuhiro.nr@teikyo-u.ac.jp} 
  
\author{Chia-Fu Yu}
\address{
(Yu) Institute of Mathematics, Academia Sinica \\
Astronomy Mathematics Building \\
No.~1, Roosevelt Rd. Sec.~4 \\ 
Taipei, Taiwan, 10617} 
\email{chiafu@math.sinica.edu.tw}

\date{\today}


\begin{abstract}
In this paper we investigate the set of connected components of complex unitary
Shimura varieties associated with CM fields.
The key input is an explicit determination of local similitude
factors in terms of the classifying invariants for Hermitian lattices due to Jacobowitz, including in the ramified dyadic case.
Combining this with a result of Kirschmer on the determinant of level groups, we obtain 
an explicit description of the image of the level group under the natural projection onto the CM torus in question, yielding an explicit formula for the number of connected components. 
\end{abstract} 

\maketitle 
\section{Introduction}

Shimura varieties play an important role in arithmetic geometry and representation theory, in particular in the Langlands program.
The set of connected components is a fundamental geometric invariant of a Shimura variety and enters into the construction and characterization of its canonical model.
We are interested in the more basic problem of computing the number of connected components, especially for the Shimura varieties of PEL-type. Our motivation comes from understanding the number of connected or irreducible components of a stratum in the reduction modulo $p$ of a Shimura variety. 

It is known that any non-supersingular Newton or Ekedahl--Oort stratum in the Siegel moduli space $\calA_g$ modulo $p$ is irreducible, due to the work of Chai--Oort~\cite{chai-oort:leaves} and Ekedahl--van der Geer~\cite{EvdGeer}, respectively. 
These results were built on the well-known fact that $\calA_g$ modulo $p$ is geometrically irreducible, while the latter result was deduced from the irreducibility of the complex space $\calA_{g}(\C)$ via a smooth arithmetic compactification~\cite{FC}. 

It is generally believed that, in the good reduction case, there is a natural bijection between the sets of connected components of the geometric special fiber and the geometric generic fiber. This has been confirmed for a large class of Shimura varieties through smooth arithmetic compactifications due to K.-W.~Lan and K.~Madapusi Pera; see~\cite{Lan,MadapusiPera} for details.     

For a more general Shimura variety $\calM$ modulo a good prime $p$, it is expected that the number of connected or irreducible components of a stratum $\calW$ in each connected component of $\calM$
is the same. Thus, the problem of determining the number of connected or irreducible components of a stratum $\calW$ 
reduces to the following two problems:
\begin{itemize}
    \item [(a)] Determine the number of connected components of the associated complex Shimura variety.
    \item[(b)] Determine the number of connected or irreducible components of $\calW$ in one connected component of $\calM$.
\end{itemize}
In this paper, we address (a) for unitary Shimura varieties associated with CM fields, taking as level subgroup the stabilizer of an arbitrary
Hermitian lattice.

    For problem (b), Achter~\cite[Theorem~1.1]{Achter:GU1n-1} showed that for unitary Shimura varieties  associated to $\GU(1,n-1)$ with $n \geq 3$, every non-supersingular Newton stratum is irreducible in each connected component of $\calM$ modulo an inert prime $p$. 
    For Shimura varieties of Hodge type with hyperspecial level at $p$,
Kret and Shin gave a local criterion for a $\Q$-non-basic central
leaf\footnote{This means that its Newton class is non-basic in every $\Q$-simple adjoint factor.} to be irreducible in each connected component of $\calM$; see \cite[Section 8.2]{KS} for more details and references therein.

    Problem (a) is easier for Shimura varieties of PEL-type C:  these varieties are all irreducible whenever the level group is maximal, just as in the case of Siegel modular varieties. 
    The class number of orthogonal groups was computed in \cite[Chapter 8]{PR}; these results can be further exploited  for computing the number of connected components in the type D case. 
    The type A case is more intricate, since the calculation involves the Tate-Shafarevich groups and Tamagawa numbers of CM tori, as shown in \cite{AAGG}, \cite[Theorem 1.1]{GSY}, and \cite[Proposition 7.3]{LOYY}; see also \cite{LOYY, Rued} for computations of the Tamagawa numbers. \\
    
Let $(E,\, \bar{ \cdot},\, V,\psi, h)$ be a PEL datum, where $E$ is a CM field with the unique positive involution $x\mapsto \bar x$. Let $F$ be the maximal totally real subfield and $\bfG$ the unitary similitude group of $(V,\psi)$.
Denote by $\bfG^{\rm der}$ the derived group of $\bfG$. Assume that $\bfG^{\rm der}(\R)$ is not compact. 
Then $(\bfG,X)$ is a Shimura datum, and for any open compact subgroup $\bfK\subset \bfG(\A_f)$, one associates a Shimura variety $\Sh_{\bfK}(\bfG,X)$ defined over the reflex field, whose $\C$-valued points are given by $\bfG(\Q)\backslash X\times \bfG(\A_f)/\bfK$. 
Our main result (Theorem~\ref{thm:con_comp}) gives an explicit formula
for the number of connected components of $\Sh_{\bfK_L}(\bfG,X)_\C$,
where $L\subset V$ is an \emph{arbitrary} $O_E$-lattice and $\bfK_L$
is the stabilizer of $L\otimes\widehat\Z$ in $\bfG(\A_f)$.

Let $D\coloneqq\bfG/\bfG^{\rm der}$ be the quotient torus and $\nu: \bfG\to D$ be the natural projection. In Proposition~\ref{prop:conn}, we show that 
\begin{equation}
    \label{eq:Prop5.4}
    |\pi_0(\Sh_{\bfK_L}(\bfG,X)_\C)|=\frac{[D(\wh \Z): \nu(\bfK_L)]}{[\mu_E: \mu_E\cap \nu(\bfK_L)]} h(D),
\end{equation} 
where $h(D)$ denotes the class number of $D$, $D(\wh \Z)\subset D(\A_f)$ is the maximal open compact subgroup, and $\mu_E$ denotes the group of the roots of unity in $E$. 
Since the class number formula in~\cite{GSY} gives $h(D)$,
our main task is to evaluate the two indices in~\eqref{eq:Prop5.4}
that involve $\nu(\bfK_L)$.
In Section~2, we compute the similitude factors of local Hermitian
lattice stabilizers. 
In Section~3, we recall Kirschmer's description of the determinants 
of lattice isometries~\cite{Kirschmer}. 
In Section 4, we return to the global CM setting and use these local
results to compute the index  $[D(\wh \Z): \nu(\bfK_L)]$. 
In Section~5, we deduce the  component formula and illustrate it in the case of a unimodular Hermitian
lattice over an imaginary quadratic field (Example~\ref{eg:im}).

\begin{thank}
Part of this work was carried out during the second author's visit to the Max-Planck-Institut f\"ur Mathematik in Bonn. He thanks the MPIM for its kind hospitality and excellent conditions. 
Terakado is supported by JSPS KAKENHI Grant Number JP26K06747.
Yu is partially supported by the NSTC grant 115-2115-M-001-008-MY3 
and the Academia Sinica grant AS-IA-112-M01.
\end{thank}

\section{Similitude factors of local lattices}
\label{subsec:similitude-factors}
\subsection{Hermitian spaces and lattices}
Let $F$ be a non-archimedean local field of characteristic zero, and let $O_F$ be its ring of integers. 
We write  $v_F:F^\times\to\Z$ for  the normalized valuation of $F$. 
We call $F$ {\it dyadic} if its residue characteristic is $2$,
and {\it non-dyadic} otherwise. 
Let $(E, \bar{\cdot})$ be one of the following $F$-algebras with involution: 
\begin{itemize}
\item 
$E$ is a quadratic field extension of $F$,  $a \mapsto \bar{a}$ is the non-trivial automorphism of $E/F$;
\item 
$E=F \oplus F$, $\overline{(a, b)}=(b, a)$. 
\end{itemize} 
We write ${\rm N}={\rm N}_{E/F} : E^{\times} \to F^{\times}$ for the norm map of $E/F$ given by  ${\rm N}(b)=  b \bar{b}.$ 
Let $O_E$ denote the maximal order in $E$.
Thus $O_E$ is the ring of integers of $E$ in the field case,
and $O_E=O_F\oplus O_F$ in the split case.

A \emph{Hermitian space} over $E$ is a free $E$-module $V$ of finite rank equipped with a Hermitian form $\varphi  : V \times V \to E$. 
By definition, $\varphi$ satisfies
\begin{equation}
\label{herm}
\begin{gathered}
\varphi(x+y, z)  =\varphi(x, z)+ \varphi(y, z), \quad 
\varphi(ax, by)  =a \bar {b} \cdot \varphi(x, y), 
\\
\varphi(y, x) =\overline{\varphi(x, y)},
\end{gathered}
\end{equation}
for $x, y, z \in V$ and $a, b\in E$. 
A \emph{Hermitian lattice}   over $O_E$ is an $O_E$-lattice $L$ (that is, a free $O_E$-module of finite rank) equipped with a form  $\varphi : L \times L \to O_E$ satisfying relations  \eqref{herm} 
for $x, y, z \in L$ and $a, b\in O_E$. 
In this paper, all Hermitian spaces and lattices are assumed
to have positive rank and to be nondegenerate; an $O_E$-lattice in a Hermitian space will be of full rank, unless  otherwise specified.
For a lattice $L$, nondegeneracy refers to the induced
Hermitian form on $V=L\otimes_{O_F}F$.
In either case, this means that, for $x\in V$,
the condition $\varphi(x,V)=0$ implies $x=0$.
An {\it isometry} between Hermitian $O_E$-lattices $(L,\varphi)$
and $(L',\varphi')$ is an $O_E$-linear isomorphism
$f:L\to L'$ such that
$\varphi'(f(x),f(y))=\varphi(x,y)$ for all $x,y\in L$.
We write $L\simeq L'$ if such an isometry exists.

Suppose $E/F$ is a quadratic field extension. 
Let $\{e_i\}$ be a basis of a Hermitian space $V$ over $E$. 
We call the matrix $\Phi\coloneqq (\varphi(e_i, e_j))$ the \emph{Gram matrix} of $\{e_i\}$. 
Let $dV$ denote the  image of $\det \Phi$ under the natural projection   $F^{\times} \to F^{\times}/{\rm N}(E^{\times})$. 
Then $dV$ is  independent of the choice of $\{e_i\}$. 
We call $dV$ 
 the  \emph{determinant} of $V$. 
 By \cite[Theorem 3.1]{Jacobowitz}, 
the dimension and  determinant are complete isomorphism invariants of Hermitian spaces. 
Similarly,  for a Hermitian lattice 
$L$ with $O_E$-basis $\{e_i\}$, the determinant $dL$ is defined as the  image of $\det \Phi= \det(\varphi(e_i, e_j))$ under the projection   $F^{\times} \to F^{\times}/{\rm N}(O_E^{\times})$.  
The \emph{scale} $\mathfrak s(L)$ and the \emph{norm}  $\mathfrak n(L)$ of  a Hermitian lattice $L$ are the $O_{E}$-ideals defined as 
  \[ \mathfrak s(L)\coloneqq\{ \varphi(x, y) \mid  x, y \in  L \}, \quad  
 \mathfrak n(L)\coloneqq \sum_{x \in L} \varphi(x, x) \cdot O_{E}. \]
 These satisfy $\mathfrak n(L) \subseteq \mathfrak s(L)$. 
If $\mathfrak s(L)=\mathfrak n(L)$, 
 the lattice $L$ is called {\it normal},  
otherwise {\it subnormal}. 

\subsection{Jordan splittings and Jacobowitz's classification}
We recall the parts of Jacobowitz's classification that will be
used to determine the similitude factors of Hermitian lattices.
In this subsection, suppose $E/F$ is a quadratic field extension. 
Let  $\mathfrak P$ denote the maximal ideal of $O_E$.  
A Hermitian $O_E$-lattice $L$ is called $\mathfrak P^i$-{\it modular} if $L=\mathfrak P^i L^{\vee, \varphi}$, 
where $L^{\vee, \varphi} \coloneqq \{ x \in L \otimes_{O_F}F \mid \varphi(x, L) \subseteq O_E \}$ is the dual lattice of $L$. 

We write $L=L_1 \oplus  \cdots \oplus L_t$ to indicate that a lattice  $L$ is the direct sum of mutually orthogonal sublattices $L_1, \ldots, L_t$. 
Such a decomposition is called a {\it Jordan splitting} if each $L_{\lambda}$ is modular and $\mathfrak s(L_1) \supsetneq \mathfrak s(L_2) \supsetneq \cdots \supsetneq \mathfrak s(L_t)$.  
Two Jordan splittings $L=\bigoplus_{1 \leq \lambda \leq t} L_{\lambda}$ and
$M=\bigoplus_{1 \leq \lambda \leq T}M_{\lambda}$
are said to be of the {\it same type}
if $t=T$ and, for each $\lambda$, $\mathfrak s(L_{\lambda})=\mathfrak s(M_{\lambda})$, $\rank L_{\lambda}= \rank M_{\lambda}$, and $L_{\lambda}$ and $M_{\lambda}$ are both normal or both subnormal. 
By \cite[Section  4]{Jacobowitz}, any lattice has a Jordan splitting, and any  
two Jordan splittings of a lattice $L$ are of the same type. 
 
For each $k \in \Z$ we put 
\[ L(k) \coloneqq \{x \in L \mid \varphi(x, L)\subseteq \mathfrak P^k\}. \]
For a Jordan splitting $L=\bigoplus L_{\lambda}$, define the integers $s(\lambda)$, $u(\lambda)$, and $m(\lambda)$ by 
\begin{align}
\begin{split}\label{eq:inv}
\mathfrak s(L_\lambda) = & 
\mathfrak P^{s(\lambda)},
\quad
\mathfrak n(L(s(\lambda)))=\mathfrak P^{u(\lambda)} \qquad (1 \leq \lambda \leq t), 
\\
m(\lambda)  \coloneqq  & 
u(\lambda)+u(\lambda+1)-2s(\lambda) \qquad (1 \leq \lambda <t). 
\end{split}
\end{align}
These are  independent of the chosen Jordan splitting (\cite[Section  4]{Jacobowitz}). 

Let $L$ and $M$ be Hermitian $O_E$-lattices and let $I \subset O_E$ be a proper ideal. 
We write $dL/dM\cong  1 \pmod I$ if there are $O_E$-bases $\{x_i\}$ and $\{y_i\}$ of $L$ and $M$, respectively, such that their Gram matrices $\Phi_L$ and $\Phi_M$ satisfy 
\[ v_{F}(\det \Phi_L)=v_F(\det \Phi_M), \qquad  \det(\Phi_L) / \det (\Phi_M) \equiv 1 \pmod I.\]

\begin{thm}[{\cite[Theorems~7.1, 8.2,  and 11.4]{Jacobowitz}}]\label{thm:Jac}
Let $L$ and $M$ be two Hermitian $O_E$-lattices  with Jordan splittings $\bigoplus L_{\lambda}$ and $\bigoplus M_{\lambda}$, respectively. 

(1) Suppose that $E/F$ is unramified.
Then $L$ and $M$ are isometric if and only if they are of the same type. 

  (2) Suppose that $E/F$ is ramified and non-dyadic.
Then $L$ and $M$ are isometric if and only if they are of the
same type and $dL_{\lambda}=dM_{\lambda}$
(as elements of $F^{\times}/\N(O_{E}^{\times}))$ for  each index $\lambda$ for which $s(\lambda)$ is even. 

(3) Suppose that $E/F$ is ramified and dyadic.
Then $L$ and $M$ are
isometric if and only if the following four  conditions hold:
\begin{itemize}
    \item[(i)] $L$ and $M$
 are of the same type. 
 \item[(ii)]
 $d L = d M$ as elements of  $F^{\times}/\N(O_E^{\times})$.
 \item[(iii)] $u_L(\lambda)=u_M(\lambda)$ for all $1 \leq \lambda \leq t$.
 \item[(iv)]
 $d(L_1\oplus\cdots\oplus L_j)/
d(M_1\oplus\cdots\oplus M_j)
 \cong 1\pmod{\mathfrak P^{m(j)}}$ for all $1 \leq j < t$. 
 \end{itemize}
\end{thm}
 \subsection{Similitude factors}
 For a commutative ring  $R$, we write $\mathbb G_{{\rm m},R}$
for the multiplicative group over $R$.  

\begin{defn}\label{def:sim}
Let $(V, \varphi)$  be a  Hermitian space over $E$.

(1) The \emph{unitary similitude group} associated with $(V, \varphi)$, denoted by $G=\GU(V, \varphi)$, is the reductive group  over $F$ whose $R$-points, for any
$F$-algebra $R$, are given by 
\begin{align}\label{def:GU}
G(R)= \{(g, c)  \in (\End_{E_R}( V_R) )^{\times} \times R^{\times}  \mid 
\varphi(gx, gy)=c \cdot \varphi(x, y) \ {\text{for}} \  x, y \in V_R\}.\end{align}
Here, we write $E_R=E\otimes_F R$ and $V_R=V \otimes_F R$.

(2) The {\it similitude character} of $G$ is defined by the second projection: 
\[\Sim : G \to \mathbb G_{{\rm m}, F}, \ (g, c) \mapsto c.\]
The similitude factor (or multiplier) $c$    is uniquely determined by $g$. 
We write ${\rm sim}(g)\coloneqq {\rm sim}((g, c))=c$ by abuse of notation.  

(3) For a full $O_E$-lattice $L \subset V$,  
let ${\rm K}_{L} \coloneqq {\rm Stab}_{G(F)}L$  denote its  stabilizer in $G(F)$. 
The {\it group of similitude factors of $L$} is defined   by 
\[
{\rm Sim}(L) \coloneqq 
\Sim({\rm K}_{L}) 
\subset F^\times.\]
\end{defn}

We first record two elementary observations.
\begin{lemma}
\label{lem:basic-similitude}
Let $L$ be a Hermitian $O_E$-lattice of rank $n$. 

\begin{enumerate}
    \item [\rm (1)] 
$
\N(O_E^\times)
\subseteq
{\rm Sim}(L)
\subseteq
O_F^\times.
$
\item[\rm (2)] 
$\N({\rm det}_E (g))=\Sim(g)^n$ 
for any element $g\in \K_{L}$. 
\end{enumerate}
\end{lemma}

\begin{proof}
(1) If $u\in O_E^\times$, multiplication by $u$ is an
$O_E$-linear automorphism of $L$ and $\Sim(u)=\N(u)$.
This proves the first inclusion. 
If  $gL=L$ and
$\Sim(g)=c$, then  
$\mathfrak s(L) =\mathfrak s(gL) = 
c \mathfrak s(L)$.  
It follows that $c\in O_F^\times$, which proves the second inclusion. 

(2)  Let $\{e_i\}$ be an $O_E$-basis of  $L$, inducing an isomorphism $\End_{O_E}(L) \simeq \Mat_n(O_E)$. 
Then ${g}^t \, \Phi \,  \bar{g}= c  \, \Phi$, where $\Phi$ denotes the Gram matrix of  $\{e_i\}$. 
Taking determinants gives
the equality. 
\end{proof}
\begin{lemma}\label{lem:L^c}
For a Hermitian $O_E$-lattice $(L, \varphi)$ and $c \in O_F^\times$, let $L^{(c)}$ denote the Hermitian lattice having
the same underlying $O_E$-module as $L$ and Hermitian form
$c \varphi$. 

Then $c  \in {\rm Sim}(L)$ if and only if 
$L \simeq L^{(c)}$. 
\end{lemma}
\begin{proof}
An $O_E$-linear automorphism $g$ of $L$ has similitude factor $c$ if and only if
$\varphi (gx,gy)=c \varphi (x,y)$, 
which is precisely the condition that
$g: L^{(c)} \to L$ 
be an isometry of Hermitian lattices.    
\end{proof}
We next reformulate Jacobowitz's partial determinant
congruences for scalar twists in terms of higher unit groups. 
Let $\mathfrak p$ denote  the maximal ideal of $O_F$. 
Put
$$
{\rm U}_F^q \coloneqq 1+\mathfrak p^q
\qquad(q\geq1),
\qquad
{\rm U}_F^0 \coloneqq O_F^\times.
$$
\begin{lemma}
\label{lem:det-congruence}
Assume that $E/F$ is ramified. 
Let $L$ be a Hermitian
$O_E$-lattice of rank $r$, let $c\in O_F^\times$,
and let $m\geq1$.   
Then ${dL}/{dL^{(c)}}\cong 1\pmod{\mathfrak P^m}$ if and only if 
$c^r\in \N(O_E^\times)
{\rm U}_F^{\lceil m/2\rceil}$. 
\end{lemma}
\begin{proof}
Fix an $O_E$-basis of $L$, and let $\Phi$ and $\Phi^{(c)}=c \Phi$ be the  Gram matrices of $L$ and $L^{(c)}$ with respect to this basis. 
Then $\det(\Phi)/\det(\Phi^{(c)})= c^{-r}$. 
After changing the bases of $L$ and $L^{(c)}$ by
$A,B\in\GL_r(O_E)$, respectively, this ratio becomes
$c^{-r}\N(\det A\det B^{-1})$.
Every $u\in O_E^\times$ occurs as $\det A\det B^{-1}$:
take $A=\diag(u,1,\ldots,1)$ and $B=I_r$.
Hence 
${dL}/{dL^{(c)}}\cong 1\pmod{\mathfrak P^m}
$
is equivalent to the existence of $u\in O_E^\times$ such
that $c^{-r}\N(u)\in 1+\mathfrak P^m$, 
or equivalently, 
$$
c^r\in
\N(O_E^\times)
\bigl(F^\times\cap(1+\mathfrak P^m)\bigr)= 
\N(O_E^{\times}) \bigl( 1+\mathfrak p^{\lceil m/2\rceil}\bigr).$$
\end{proof}
We now determine $\operatorname{Sim}(L)$ in all cases. Let
$\mathfrak D_{E/F}$ 
denote the different of $E/F$. 

\begin{thm}
\label{thm:similitude-image}
Let $L$ be a Hermitian $O_E$-lattice of rank
$n$.

\begin{enumerate}
\item[\rm (1)]
If $E/F$ is either an unramified field extension or $E=F \oplus F$, then ${\rm Sim}(L)=O_F^\times$.

\item[\rm (2)]
Suppose that $E/F$ is  ramified  and non-dyadic. Choose a Jordan splitting
$L=L_1 \oplus \cdots \oplus  L_t$.  
Then 
\begin{align*}
\operatorname{Sim}(L)=
\begin{cases*}
 O_F^\times &  
if 
$\rank_{O_E}  L_{\lambda}$ is even for every $\lambda$ such that $s(\lambda)$ is even; \\ 
   \N(O_E^\times) & otherwise. 
\end{cases*}
\end{align*}
In particular, if $n$ is odd, then
${\rm Sim}(L)=\N(O_E^\times)$.

\item[\rm (3)]
Suppose $E/F$ is ramified  and dyadic.
Choose a Jordan splitting 
$
L=L_1\oplus \cdots\oplus L_t,
$ 
ordered so that $s(1) < \cdots < s(t)$, and write 
$
\mathfrak D_{E/F}=\mathfrak P^\delta
$.
Put
$$
r_j
\coloneqq 
\rank 
(L_1\oplus \cdots\oplus  L_j),
\qquad
1\leq j<t. 
$$

\begin{itemize}
    \item[(i)] If $n$ is odd, then
$ \operatorname{Sim}(L)=\N(O_E^\times).$
   \item[(ii)] If $n$ is even, then
\begin{align*}
\operatorname{Sim}(L)=
\begin{cases*}
    O_F^{\times} & if $m(j) \leq 2\delta-2$ 
for every $j$ such that $r_j$ is odd; 
\\
\N(O_E^\times) & otherwise. 
\end{cases*}
\end{align*}
\end{itemize}

\end{enumerate}
\end{thm}

\begin{proof}
Part~(1) follows immediately from Lemma~\ref{lem:basic-similitude}, 
since the norm map
$\N: O_E^\times\to O_F^\times$  
is surjective if $E/F$ is an unramified quadratic extension or $E=F \oplus F$. 

We prove (2) using Lemma \ref{lem:L^c} and Theorem \ref{thm:Jac} (2).   
Let $c\in O_F^\times$. 
The lattices $L$ and $L^{(c)}$ have
Jordan splittings of the same type. 
On the $\lambda$-th Jordan
component, multiplication of the Hermitian form by $c$ changes the
determinant by
\begin{equation}\label{eq:det}
dL_\lambda^{(c)}
=
c^{n_\lambda}dL_\lambda, \quad \text{where} \quad n_\lambda=\rank_{O_E}  L_\lambda. 
\end{equation}
Consequently, $
L\simeq L^{(c)}
$
if and only if 
$c^{n_\lambda}\in \N(O_E^\times)$ 
for every $\lambda$ such that $s(\lambda)$ is even. 
Since $[O_F^\times:\N(O_E^\times)]=2$, 
 a nonnorm unit $c \in O_F^{\times}-\N(O_E^{\times})$ satisfies $c^{n_\lambda}\in \N(O_E^\times)$  exactly when $n_\lambda$ is even. This
proves the first part of (2). 
Since every modular component $L_{\lambda}$ with $s(\lambda)$ odd has even rank
\cite[Proposition 8.1]{Jacobowitz}, the above  criterion also shows
that $\operatorname{Sim}(L)=\N(O_E^\times)$ whenever $L$ has odd rank.

It remains to prove (3). 
Let 
$c\in O_F^\times$.  
Scaling the form $\varphi$ by $c$ does not change the type of a Jordan splitting,
nor does it change any of the invariants $u(\lambda)$ or
$m(\lambda)$. 
Thus, by Lemma \ref{lem:L^c}, Theorem \ref{thm:Jac} (3), and equality \eqref{eq:det}, the lattices $L$ and $L^{(c)}$ are
isometric if and only if the following two conditions hold:
\begin{align}
c^n&\in \N(O_E^\times), 
\label{eq:total-det} 
\\ 
d(L_1\oplus\cdots\oplus L_j)/
d(L_1^{(c)}\oplus\cdots\oplus L_j^{(c)})
 & \cong 1\pmod{\mathfrak P^{m(j)}}
\qquad(1\leq j<t).
\label{eq:partial-det}
\end{align}

If $n$ is odd, \eqref{eq:total-det} implies
 $c\in \N(O_E^\times)$ since 
$[O_F^\times : \N(O_E^\times)]=2$.
Combining this with 
Lemma~\ref{lem:basic-similitude}, we obtain  $
\operatorname{Sim}(L)=\N(O_E^\times)
$.

Suppose now that $n$ is even. Then \eqref{eq:total-det} is automatic,
since 
$
c^n=\N(c^{n/2})$.  
From Lemma~\ref{lem:det-congruence}, it follows that condition
\eqref{eq:partial-det} is equivalent to
\begin{equation}
\label{eq:partial-norm-coset}
c^{r_j}
\in
\N(O_E^\times)
{\rm U}_F^{q_j},
\qquad
q_j \coloneqq \left\lceil\frac{m(j)}{2}\right\rceil \qquad (1 \leq j < t).
\end{equation} 
 We write $\mathfrak p^\delta=\N(\mathfrak D_{E/F})$ for the discriminant of $E/F$. 
By \cite[Ch.~VI, Section 3, Corollary 2 to Proposition 6]{SerreLF}, the discriminant is equal to the conductor of the quadratic character associated with $E/F$. 
Moreover, the conductor exponent is the least integer $q$ for which 
${\rm U}_F^q$ lies in $\N(E^{\times})$ by \cite[Ch.~XV, Section 2, Corollary 2 to Theorem 1]{SerreLF}.   
 Since $\N(E^{\times}) \cap O_F^{\times}=\N(O_E^{\times})$, it follows that 
$$
{\rm U}_F^\delta\subseteq \N(O_E^\times),
\qquad
{\rm U}_F^{\delta-1}\not\subseteq \N(O_E^\times).
$$
Since $[O_F^{\times} : \N(O_E^\times)]=2$, we obtain 
\begin{equation}
\label{eq:norm-filtration}
\N(O_E^\times){\rm U}_F^q = 
\begin{cases*}
O_F^\times & if $q<\delta$;\\
\N(O_E^\times) & if $q\geq\delta$.
\end{cases*}
\end{equation}
Choose a nonnorm unit $c\in O_F^\times-\N(\O_E^{\times})$. 
If $r_j$ is even,
then 
  $c^{r_j}=\N(c^{r_j/2})$  
and \eqref{eq:partial-norm-coset} is automatic. 
If $r_j$ is odd, then $c^{r_j}$ remains a nonnorm unit, and condition 
\eqref{eq:partial-norm-coset} holds if and only if  $q_j<\delta$, by \eqref{eq:norm-filtration}.
This is equivalent to
$
m(j)\leq2\delta-2.
$ 
Thus, a nonnorm unit occurs in ${\rm Sim}(L)$  if and only if this condition holds at every index $j$ for which $r_j$
is odd. 
\end{proof}
\begin{cor}
\label{cor:modular-similitude}
Let $L$ be as in Theorem~\ref{thm:similitude-image}. 
If $E/F$ is ramified and $L$ is modular, 
then
\[
{\rm Sim}(L)
=
\begin{cases*}
\N(O_E^\times) & if $n$ is odd; 
\\
O_F^\times & if $n$ is even.
\end{cases*}
\]
\end{cor}
\begin{proof}
Since $L$ is modular, it admits a Jordan splitting with
a single component.
The odd-rank case follows directly from
Theorem~\ref{thm:similitude-image} (2) and (3).
If $n$ is even, the condition for $\operatorname{Sim}(L)=O_F^\times$ in part~(2) is satisfied,
while the condition in part~(3) is vacuous.
\end{proof}

\section{Determinant groups of local lattices}\label{ss:det}
We describe the result on the determinant of the stabilizer of any local lattice due to Kirschmer~\cite{Kirschmer}.  
Let $F$ be a non-archimedean local field of characteristic zero,
and let $E$ be a quadratic \'etale $F$-algebra. 
Let $(V, \varphi)$ be a nondegenerate Hermitian $E$-space of positive rank, and let ${\rm U}(V, \varphi)=\ker (\Sim : G \to \mathbb G_{{\rm m}, F})$ be its unitary group. 
For an $O_E$-lattice $L \subset V$, let  
$\K_L^1$ denote its stabilizer in ${\rm U}(V, \varphi)(F)$. 
Then 
\[\K_L^1 = \{ g \in \K_{L} \mid \Sim(g)=1 \}=\{ g\in \Aut_{O_E}(L) \mid \varphi(gx,gy)=\varphi(x, y) {\text{ for }} x, y \in L\}.\]  
The determinant morphism $\det : {\rm U}(V, \varphi) \to \Res_{E/F} \mathbb G_{{\rm m}, E}$ induces, by restriction, a homomorphism
\[ \det : \K_L^1 \to O_E^{\times}.\]

We use the notation 
\begin{align*}
    O^1_{E}  \coloneqq \{ u \in O_E^{\times} \mid \N(u)=1\}, \qquad  
    O_E^{1, \circ} \coloneqq \{ u \bar{u}^{-1} \mid u \in O_{E}^{\times}\} \subseteq O^1_{E}.
\end{align*}
By \cite[Remark 3.4 and Lemma 3.5]{Kirschmer}, if $E/F$ is ramified, then 
\begin{equation}\label{eq:-}
    [O_E^1 : O_E^{1, \circ}]=2,  \qquad O_E^{1, \circ}=\{ u \in O^1_E \mid u \equiv 1 \pmod {\mathfrak D_{E/F}}\}. 
\end{equation} 
\begin{thm}[{\cite[Corollary 3.6 and Theorem 3.7]{Kirschmer}}]\label{thm:det}
Let $L$ be a Hermitian $O_E$-lattice of rank $n \geq 1$. 
\begin{enumerate}
\item[\rm (1)]
One has $O_E^{1, \circ} \subseteq \det \K_L^1 \subseteq O^1_E$.
\item [\rm (2)]
If $E/F$ is ramified, let $\mathfrak P$ be the maximal ideal of $O_E$, write $\mathfrak D_{E/F}=\mathfrak P^{\delta}$, and choose a uniformizer $\pi$ of $E$. 
Let $H(s)$ denote the hyperbolic $O_E$-lattice with Gram matrix $\begin{pmatrix}
 0  & \pi^{s}
 \\ 
 \overline{\pi}^s & 0 
 \end{pmatrix}.$ 
 
 Then $\det \K_L^1=O_E^{1, \circ}$ if $E/F$ is ramified, $n$ is even, and 
 \[L \simeq \bigoplus_{i=1}^{n/2} H(s_i), \qquad s_i \equiv \delta \pmod 2 \text{ for every } i.\]
 In all other cases, $\det \K_L^1=O^1_E$. 
 \end{enumerate}
\end{thm}

\section{Determinant--similitude images of lattice stabilizers}\label{ss:im}
Throughout the rest of this paper, let $F$ be a totally real
number field, let $E/F$ be a CM quadratic extension. 
Denote by $O_F$ and $O_E$ the rings of integers of $F$ and $E$, respectively. In this section, we determine the index $[D(\wh \Z):\nu(\bfK)]$ explicitly, which is the main part of this paper. 
Here $\nu: \bfG \to D\coloneqq \bfG/\bfG^{\rm der}$ is the natural projection from a unitary similitude group $\bfG$ associated with $E/F$ to its maximal abelian quotient $D$, and $\bfK\subset \bfG(\A_f)$ is the stabilizer of an arbitrary $O_E$-lattice; see Subsection 4.1 for more precise notation.

\subsection{The unitary similitude group and its abelian quotient} For any number field $K$, denote by $T^K\coloneqq \Res_{K/\Q}\mathbb G_{{\rm m},K}$ the torus over $\Q$ of the multiplicative group of $K$, where $\Res_{K/\Q}$ denotes the restriction of scalars from $K$ to $\Q$ in the sense of Weil. 
We write
\[
\N=\N_{E/F}: T^E \to T^F
\]
for the norm homomorphism.

Let
$(V,\varphi)$ be a nondegenerate Hermitian $E$-space of rank
$n\geq 1$. 
Let $\GU(V,\varphi)$ denote the unitary $F$-similitude group
over $F$, defined by the same formula as in \eqref{def:GU}.
 We define the {\it unitary similitude group with rational
similitude factor} by 
 \[ \bfG \coloneqq \Res_{F/\Q} \GU(V, \varphi) \times _{T^F} \Gm_{,\Q},  
\]
where $\mathbb G_{{\rm m},\Q}$ is regarded as a subgroup of
$T^F$ via the natural embedding.
Let $\bfG^{{\rm der}}=\Res_{F/\Q}\SU(V, \varphi)$ be the derived subgroup of $\bfG$ and   
$D\coloneqq \bfG/{\bf G}^{\der}$ be the quotient  torus  over $\Q$.  
By Kottwitz \cite[Section ~7]{Kottwitz},  
we have an isomorphism 
\begin{equation}\label{eq:D}
 D \simeq  \{(x, c) \in T^E \times \mathbb G_{{\rm m}, \Q} \mid \N(x)=c^n\}, 
\end{equation}
under which the natural projection $\nu: \bfG \to D$ is given by
\[\nu=({\rm det}_E, \Sim) : \bfG \to D, \quad (g, c) \mapsto ({\rm det}_E (g), \Sim (g)).\] 
Note that $\ker \Sim=\Res_{F/\Q}{\rm U}(V, \varphi)$.
We define subgroups $T^{E, \Q}$ and $T^{E, 1}$ of $T^E$ by 
\begin{align*}
    T^{E, \Q} & \coloneqq 
\{
z\in\Res_{E/\Q}\mathbb G_{{\rm m},E}  \mid \N(z) \in {\bbG}_{{\rm m}, \Q}\}, 
\\
T^{E, 1} & \coloneqq \{ z \in \Res_{E/\Q}\mathbb G_{{\rm m}, E} \mid \N(z)=1\}.
\end{align*}
Then 
\begin{align}\label{torus}
f : D  \xrightarrow{\sim} 
\begin{cases}
T^{E, \Q} 
\\ 
T^{E,1} \times \bbG_{{\rm m}, \Q},
\end{cases}
\quad 
(x, c) \mapsto 
\begin{cases}
x c^{\frac{1-n}{2}} & {\text{if $n$ is odd}}; 
\\ 
(xc^{-n/2}, c) & 
{\text{if $n$ is even}}.
 \end{cases}
\end{align}
\subsection{Images of lattice stabilizers}\label{ss:lattice-images} 
 For a finite place $v$ of $F$, let $F_v$ denote the completion of $F$ at $v$. 
 Put $E_v \coloneqq E \otimes _F F_v$ and   $V_v\coloneqq V\otimes_F F_v$, and let
$\varphi_v:V_v\times V_v\to E_v$
denote the scalar extension of $\varphi$.  
Let $L\subset V$ be an $O_E$-lattice 
with $\varphi(L,L)\subseteq O_E$.
Put $L_p \coloneqq L \otimes \Z_p$ for a prime $p$ and $L_v \coloneqq L \otimes_{O_E} O_{E_v}$ for each finite place $v \mid p$. 
Let $\bfK_{L_p} \subset \bfG(\Q_p)$ denote the stabilizer of $L_p$:
\[\bfK_{L_p} \coloneqq {\rm Stab}_{\bfG(\Q_p)}L_p = 
\{ ((g_v), c) \in \prod_{v \mid p} \K_{L_v} \times \Z_p^{\times} \mid 
\Sim (g_v)=c \text{ for all } v \mid p \}. \]
For the second equality, note that a common similitude factor  
$c \in \Q_p^{\times}$ lies in $O_{F_v}^{\times}$ for every $v \mid p$  by Lemma \ref{lem:basic-similitude}. 
Since $O_{F_v}^\times\cap\Q_p^\times=\Z_p^\times$,
we have $c\in\Z_p^\times$.
  
Let $\mathcal S(L)$ be the set of finite places $v$ of $F$
ramified in $E/F$ {such that}  ${\rm Sim}(L_v)=\N_{E_v/F_v}(O_{E_v}^{\times})$. 
Theorem~\ref{thm:similitude-image} gives an explicit criterion
for $v\in \calS(L)$ in terms of the ranks of the Jordan
components of $L_v$ and the integers $s(\lambda)$ and $u(\lambda)$
defined in \eqref{eq:inv}. 
For each prime $p$, define
 \begin{equation}\label{eq:defC_p}  
  C_{p}(L) \coloneqq \Z_{p}^{\times} \cap \bigcap_{v \mid p, v \in \calS(L)} \N_{E_v/F_v}(O^{\times}_{E_v}).
  \end{equation}
We have $C_p(L)=\Z_p^\times$ if there is no place in $\mathcal S(L)$
above $p$.
Then, the group $\Sim (\bfK_{L_p})$ of common similitude factors of $\bfK_{L_p}$ is   \begin{equation}\label{eq:C_p}
  \Sim (\bfK_{L_p})=C_p(L). 
 \end{equation}
Indeed, 
   a unit $c \in \Z_{p}^{\times}$ occurs as a common similitude factor if and only if it occurs at every $v \mid p$. 
By Theorem \ref{thm:similitude-image}, the only restrictions are the norm conditions at places in $\mathcal S(L)$.  

 Note that we have $\Z_{p}^{\times 2} \subseteq C_{p}(L) \subseteq \Z_{p}^{\times}$. 
 Define an integer $a_{p}(L)$ by 
 \[[\Z_{p}^{\times} : C_{p}(L)]=2^{a_p(L)}.\] 
 More explicitly, for odd $p$, choose a nonsquare unit $u_{p} \in \Z_{p}^{\times}$. 
 Then $a_{p}(L)=0$ or $1$ according as $u_{p} \in C_{p}(L)$  or not.  
 At $p=2$, one has 
$\Z_2^\times/(\Z_2^\times)^2
=\{[1],[-1],[5],[-5]\}\simeq(\Z/2\Z)^2$. Hence   
 \begin{align*}
     a_{2}(L)= 
     \begin{cases*}
         0 & if $-1, 5, -5 \in C_2(L)$; 
         \\
         1 & if exactly one of $-1, 5,-5$ belongs to $C_2(L)$;
         \\
         2 & if $C_2(L) \cap \{-1, 5, -5\} = \emptyset$.  
     \end{cases*}
 \end{align*}

We retain the notation $\K_{L_v}^1$, $O^1_{E_v}$ and $ O_{E_v}^{1, \circ}$ from  Section \ref{ss:det}.   
  If $E_v/F_v$ is ramified, we write $\mathfrak P_v$ for the maximal ideal of $O_{E_v}$, and write  $\mathfrak D_{E_v/F_v}=\mathfrak P_v^{\delta_v}$. In view of Theorem~\ref{thm:det}, we let
 $\mathcal T(L)$ be the set of finite  places $v$ of $F$ such that $E_v/F_v$ is ramified, and there is an isomorphism
 \begin{equation}\label{eq:T}
 L_v \simeq \bigoplus_{i=1}^{n/2} H(s_i), \qquad s_i \equiv \delta_v \pmod 2.
 \end{equation}
 In particular, if $n$ is odd, then $\mathcal T(L)$ is empty. Then $[O^1_{E_v}:\det(\K^1_{L_v})]=2$ if and only if $v\in \calT(L)$. 
  
 Let $D(\Z_{p})$ denote the unique maximal compact subgroup of $D(\Q_{p})$. We have
 \[ D(\Z_{p})= \{ ((x_v),c) \in \prod _{v \mid p}O^{\times}_{E_v} \times  \Z_{p}^{\times} \mid  \N(x_v)=c^n \}.\]
 The restriction of $\nu$ induces a homomorphism $\nu=({\rm det}_E, \Sim) : \bfK_{L_p} \to D(\Z_p)$. 
 \begin{prop}\label{thm:num} 
 Let $L$ be a Hermitian $O_E$-lattice of rank $n$.  

\begin{enumerate}
    \item[\rm (1)]
     If $n$ is odd, then $\nu(\bfK_{L_p})=D(\Z_{p})$ for every prime $p$. 

     \item[\rm (2)]
     If $n$ is even, put $b_{p}(L)\coloneqq \lvert \{ v\in \mathcal T(L) :  v \mid p\} \rvert$. 
     Then 
     \[ [D(\Z_{p}) : \nu(\bfK_{L_p})]=2^{a_{p}(L)+b_{p}(L)}.\]
     \end{enumerate}
 \end{prop}
 \begin{proof}
    There is a commutative diagram 
\begin{align*}\label{diagram}
 \begin{CD}
  1 @>>>
  \bfK^1_{L_p}=\prod_{v \mid p} \K_{L_v}^1 
  @>>> 
 \bfK_{L_{p}} 
  @>{{\rm sim}}>> 
 C_{p}(L)
  @>>> 1
  \\ 
  @. 
   @V{\det}VV 
 @V{\nu}VV
 @V{\subset}VV
 @. 
  \\ 
  1 @>>> 
  O^1_{E_{p}}=\prod_{v \mid p}O_{E_v}^1
  @>>>
  D(\Z_{p}) 
  @>{\rm{pr}_2}>>
 {\rm{pr}}_2(D(\Z_{p})) 
  @>>> 1
  \end{CD}
\end{align*}
  where the horizontal sequences are exact. 
  It follows that 
  \begin{equation*}\label{eq:nu}
   [D(\Z_{p}) : \nu(\bfK_{L_{p}})]= [ {\rm pr}_2(D(\Z_{p})) : C_{p}(L)] \cdot \prod_{v \mid p}[O_{E_v}^1 :\det \K_{L_v}^1].       
  \end{equation*}
   By the description of $D$ in \eqref{torus},  the group  
${\rm {pr}}_2(D(\Z_{p}))$ equals  $\Z_p^{\times} \cap \bigcap_{v \mid p} 
\mathbf N_{E_v/F_v}(O_{E_{v}}^{\times})$ or $
{\Z}_{p}^{\times}$ according as $n$ is odd or even. 
Combining this with 
 \eqref{eq:defC_p} and
Theorem~\ref{thm:similitude-image}, we obtain $[ {\rm pr}_2(D(\Z_{p})) : C_{p}(L)]=1$ or $2^{a_p(L)}$, respectively. 
Together with  Theorem~\ref{thm:det}, this 
proves the assertion.
\end{proof}
\begin{remark}
      More precisely, if $n$ is even, an element $((x_v), c) \in D(\Z_{p})$ lies in $\nu(\bfK_{L_{p}})$ if and only if $c \in C_{p}(L)$ and $x_v c^{-n/2} \in O_{E_v}^{1, \circ}$ for every $v \mid p$ with $v \in \mathcal T(L)$.
      This criterion can be proved directly using Theorem~\ref{thm:det}.
We omit the proof, since the criterion is not used below.
\end{remark}

\section{Connected components of unitary Shimura varieties}
\label{ss:Sh}
Let $F$, $O_F$, $E$, $O_E$, $(V,\varphi)$, $\bfG$,  and $D$ be as in
Section~\ref{ss:im}. 
Put $n \coloneqq \dim_E V$. 
Let $\A_f$ denote the ring of finite adeles of $\Q$, and put $\A=\R\times \A_f$, $\widehat\Z=\prod_p\Z_p$ where $p$ runs over all rational primes, and $\widehat{O}_E=O_E \otimes \widehat{\Z}$.
\subsection{Unitary Shimura varieties}
For each real embedding $\tau   : F \hookrightarrow \R$, 
choose an extension $\tilde{\tau} : E \hookrightarrow \C$. 
Put $V_{\tau}=V \otimes _{E, \tilde{\tau}}\C$ and choose an orthogonal decomposition 
\[ V_{\tau}=V_{\tau}^{+} \oplus V_{\tau}^{-}, 
\qquad \dim V_{\tau}^+=r_{\tau}, \quad \dim V_{\tau}^{-}=s_{\tau},\]
on which $\varphi_{\tau}$ is respectively positive and negative definite. 
Let $\bbS=\Res_{\C/\R}\Gm_{, \C}$. 
Define a morphism of $\R$-algebraic groups $h : \bbS \to \bfG_{\R}$ by 
\[ h(z)=((z \ {\rm id}_{V_{\tau}^+} \oplus \bar{z}  \ {\rm id}_{V_{\tau}^-})_{\tau}, z \bar z),  \qquad z \in \C^{\times}=\bbS(\R).\] 
Choose a totally imaginary element $\alpha \in E^{\times}$ such that  ${\rm Im} (\tilde{\tau}(\alpha)) >0$ for every $\tau$. Explicitly, choose $b \in E-F$ and put $\alpha_0=b-\bar b \neq 0$. 
By weak approximation choose $c \in F^{\times}$ whose sign at each $\tau$ agrees with the sign of ${\rm Im}(\tilde{\tau}(\alpha_0))$. 
Then $\alpha=c \alpha_0$ has the required properties. 
Define $\psi : V \times V \to \Q$ by
\[ \psi(x, y)={\rm Tr}_{E/\Q}(\alpha \varphi(x, y)).\]
This is a nondegenerate alternating $\Q$-bilinear form satisfying 
\[ \psi(bx, y)=\psi(x, \bar by) \quad (b \in E), \quad \psi(h(z)x, h(z)y)=z \bar z \psi(x, y) \quad (z \in \C^{\times}).\] 
By our choices of $\alpha$ and $h$, the real bilinear form
$(x,y)\mapsto\psi(x,h(i)y)$ on $V_{\R}$ is symmetric
and positive definite.
\begin{lemma}
    The $\Q$-group of $E$-linear $\psi$-similitudes on $V$ is precisely $\bfG$, with the same similitude character. 
\end{lemma}
\begin{proof}
    Suppose that $g$ is an $E$-linear automorphism of $V$ satisfying 
$\psi(gx,gy)=c\psi(x,y)$ for all $x,y\in V$, with $c\in\Q^\times$.
Applying this identity to $(bx,y)$ gives
${\rm Tr}_{E/\Q}\bigl(
\alpha b(\varphi(gx,gy)-c  \varphi(x,y))
\bigr)=0$ for all $b \in E$. 
The nondegeneracy of the trace pairing therefore implies
$\varphi(gx,gy)=c\varphi(x,y)$. 
The converse is immediate.
Since the trace pairing remains perfect after any base change
over $\Q$, this identifies the algebraic groups over $\Q$.
\end{proof}

We assume that $r_{\tau}s_{\tau}>0$ for at least one embedding $\tau$. 
In particular, $\dim_{E}V \geq 2$. 
Let $X$ be the $\bfG(\R)$-conjugacy class of $h$. 
Then $(\bfG, X)$ is a Shimura datum 
(\cite[2.1.1]{Deligne}).
For any open compact
subgroup ${\bfK}\subset  {\bf G}(\A_f)$, we write $\Sh_{{{\bfK}}}({\bf G},X)$ for the Shimura variety of level
${\bfK}$ associated to $({\bf G},X)$. 
For sufficiently small $\bfK$, this is a smooth quasi-projective variety over the reflex field, of dimension $\sum_{\tau}r_{\tau}s_{\tau}$. 
The complex points of $\Sh_{{{\bfK}}}({\bf G},X)$ admit the analytic description 
\begin{equation}\label{eq:ShC}
\Sh_{\bfK}(\mathbf G, X)({\C})  = 
{\bf G}(\Q)\backslash X \times {\bf G}(\A_f)/\bfK.     
\end{equation}

Let $L \subset V$ be an $O_E$-lattice with $\psi(L, L) \subseteq \Z$. 
The tuple $\calD\coloneqq(E, \bar{\cdot}, O_E, V, \psi, L, h)$ is the integral PEL datum used here. 
For a compact open subgroup $\bfK$ contained in the stabilizer of
$L\otimes\widehat\Z$, the variety $\Sh_{\bfK}(\bfG,X)_{\C}$
has the usual moduli interpretation of PEL type: it parametrizes isomorphism classes of 
complex abelian varieties $A$ of dimension $n[F:\Q]$ 
with a polarization $\lambda:A\to A^t$, a ring monomorphism $\iota:O_E\hookrightarrow \End(A)$ satisfying $\iota(a)^t \circ \lambda
   =\lambda \circ \iota(\bar a)$ for $a\in O_E$, 
and a compatible $\bfK$-level structure. 
We further require the following two conditions 
\begin{itemize}
    \item [(a)] $
 \det(T-\iota(a)\mid\Lie A)
   =
   \prod_{\tau:F\hookrightarrow\R}
   (T-\tilde\tau(a))^{r_\tau}
   (T-\overline{\tilde\tau(a)})^{s_\tau}
   \qquad(a\in O_E)$; 
   \item [(b)] there is an $E$-linear isomorphism 
   \begin{equation}\label{eq:ratcond}
       (V,\psi) \simeq (H_1(A,\Q), \<\, , \>_\lambda)
   \end{equation}
   that preserves the pairings up to a scalar in $\Q^\times$, where $\<\, ,\>_\lambda$ is the pairing induced by the polarization $\lambda$.
\end{itemize}
%
The polarization type is determined by $(L,\psi)$. 
This is a coarse moduli space in general and a fine one
for sufficiently small $\bfK$; 
see \cite[4.11--4.15]{deligne:travaux} and  \cite[\S5]{Kottwitz}.
\begin{remark}\label{rem:dual} 
The dual lattices of $(L, \varphi)$ and $(L, \psi)$ are defined as 
\[ L^{\vee, \varphi} \coloneqq  \{x \in V \mid  \varphi(x, L) \subseteq O_E\}, \qquad L^{\vee, \psi} \coloneqq  \{x \in V \mid  \psi(x, L) \subseteq \Z \},\]
respectively. 
We write $\mathfrak D_{E/\Q}^{-1}$ for the inverse of the different ideal of $E/\Q$. 
Then 
 \[L^{\vee, \psi}=\{x \in V \mid \alpha \varphi(x, L) \subseteq \mathfrak D_{E/\Q}^{-1}\}=\alpha^{-1}\mathfrak D_{E/\Q}^{-1}L^{\vee, \varphi}.\]
\end{remark}

\subsection{Connected components} 
Let $\bfG(\R)_+$ be the stabilizer of the connected component of $X$
containing $h$. 
It consists of the elements with positive similitude factor.
Put $\bfG(\Q)_+\coloneqq\bfG(\Q)\cap\bfG(\R)_+$ and
$D(\wh\Z)\coloneqq\prod_p D(\Z_p)$. 
Write
$h(D)\coloneqq|D(\Q)\backslash D(\A_f)/D(\wh\Z)|$ for the class number
of $D$. 
We write $\mu_E$ for the group  of roots of unity in $E$, considered as  a subgroup of 
$D(\A_f)$ through the identification \eqref{eq:D}  and $\zeta \mapsto (\zeta, 1)$.
\begin{prop}\label{prop:conn}
   For any compact open subgroup $\bfK \subset \bfG(\A_f)$,  
   the map $\nu$ induces a bijection 
\begin{align}\label{pi_0G_1}
 \pi_0(\Sh_{\bfK}({\bf G}, X)_{\C})   \simeq  \nu(\bfG(\Q)_+)  \backslash D(\A_f)/\nu(\bfK). 
\end{align}  
In particular, 
the number of connected components is   
\begin{align}\label{eq:pi_0}
\lvert \pi_0(\Sh_{\bfK}({\bf G}, X)_{\C})\rvert 
= \frac{\Big[D(\widehat{\Z}) : \nu(\bfK)\Big]}{\Big[  
\mu_E:\mu_E \cap \nu(\bfK)\Big]} \cdot h(D). 
\end{align}
\end{prop}
\begin{proof}
We follow the proof of \cite[Theorem~6.3]{GSY}.
For the reader's convenience, we give the details in our notation.
As in \cite[2.1.3]{Deligne}, we have 
\begin{equation*}
    \label{eq:connShKC}
\pi_0(\Sh_{\bfK}({\bf G}, X)_{\C}) \simeq \bfG(\Q)\backslash 
\bfG(\A)/ \bfG(\R)_{+} {\bfK} \simeq  \bfG(\Q)_+  \backslash \bfG(\A_f)/\bfK. 
\end{equation*}
We show that the map
$\nu : \bfG \to D$ induces a  bijection
\begin{equation}\label{eq:comp_doublecoset} 
\bfG(\Q)_+  \backslash \bfG(\A_f)/\bfK 
\to 
\nu(\bfG(\Q)_+) \backslash D(\A_f)/\nu(\bfK).    
\end{equation} 
First, $\ker\nu=\bfG^{\der}=\Res_{F/\Q}\SU(V)$
is semisimple and simply connected for $n\geq2$.
Kneser's theorem \cite[Theorem~6.4, p.~284]{PR}
therefore implies 
surjectivity of $\nu:\bfG(\Q_p)\to D(\Q_p)$ for each prime $p$. 
Since $\nu(\bfK_{L_p})=D(\Z_p)$ for almost all $p$
by Proposition~\ref{thm:num}, these local surjections
induce a surjection $\nu:\bfG(\A_f)\to D(\A_f)$.
For injectivity, suppose that $g_1, g_2 \in \bfG(\A_f)$ satisfy $\nu(g_2)=\nu(\gamma_0g_1k_0)$ for some $\gamma_0\in\bfG(\Q)_+$ and $k_0 \in \bfK$. 
Replacing $g_1$ by $\gamma_0 g_1 k_0$, we may
assume that $\nu(g_1)=\nu(g_2)$. Then $g_2g_1^{-1}$
belongs to $\bfG^{\der}(\A_f)$. 
 The group  $\bfG^{\rm der}$ is $\Q$-simple and simply connected, and $\bfG^{\rm der}(\R)$ is not compact since $r_{\tau}s_{\tau}>0$ for at least one real embedding $\tau$. 
The strong approximation theorem (\cite{Kneser}, \cite[Theorem 7.12, p.~427]{PR})  therefore implies that $\bfG^{\rm der}(\A_f)=\bfG^{\rm der}(\Q)(\bfG^{\rm der}(\A_f)\cap g_1\bfK g_1^{-1})$. 
Hence $g_2 \in \bfG^{\rm der}(\Q)g_1 \bfK$, proving the injectivity of \eqref{eq:comp_doublecoset}. 

Put $D(\Q)_+ \coloneqq  \{(x, c)\in D(\Q) \mid  c > 0\}$. 
As in \cite[proof of Theorem~6.3]{GSY}, the Hasse principle implies $\nu(\bfG(\Q)_+)=D(\Q)_+$. 
Moreover,  
$D(\Q)_+ D(\wh{\Z})=D(\Q) D(\wh{\Z})$. 
Indeed, if $n=\dim_E V$ is odd and $(x, c) \in D(\Q)$, the relation $\N(x)=c^n$ forces $c>0$ at every real place, so $D(\Q)_+=D(\Q)$. 
If $n$ is even, we have $D(\Q)=D(\Q)_+ \< \eta \>$ where $\eta \coloneqq (1, -1) \in D(\Q)\cap D(\wh{\Z})$ under the identification \eqref{eq:D}, and hence  
$D(\Q) \subset  D(\Q)_+ D(\wh{\Z})$  as desired. 

Since $D$ is commutative, the target of the natural map 
$D(\Q)_+\backslash D(\A_f)/\nu(\bfK)
\to 
D(\Q)_+\backslash D(\A_f)/D(\widehat\Z)$ has cardinality $h(D)$. 
Moreover, $D(\Q)_+\cap D(\wh{\Z})=\mu_E$,
since $\Q_{>0}\cap\wh\Z^\times=\{1\}$ and every unit in $O_E^\times$
of relative norm one is a root of unity.
 Hence, 
each fiber has cardinality
\[[D(\widehat\Z):(D(\Q)_+\cap D(\widehat\Z))\nu(\bfK)]=
[D(\widehat\Z):\mu_E\nu(\bfK)]
=
\frac{[D(\widehat\Z):\nu(\bfK)]}
     {[\mu_E:\mu_E\cap\nu(\bfK)]}.
\]
These results together with   \eqref{pi_0G_1} give  \eqref{eq:pi_0}.
See also \cite[Lemma~6.1]{GSY}. 
\end{proof}

\begin{thm}\label{thm:con_comp}
Let $L\subset V$ be an $O_E$-lattice.
Let $a_p(L)$ and $\mathcal T(L)$ be as in
\S\ref{ss:lattice-images}.
Put 
\[ \bfK_L \coloneqq {\rm Stab}_{\bfG(\A_f)}(\widehat L)= \prod_{p} \bfK_{L_p}, \quad \text{where} \quad \widehat L\coloneqq L\otimes\widehat\Z.\] 
\begin{enumerate}
    \item[\rm (1)] 
    Choose a generator $\zeta_E$ of $\mu_E$ and define
    \begin{align*}
        \varepsilon(L) \coloneqq 
    \begin{cases*}
        0 & if $\zeta_E \equiv 1 \pmod {\mathfrak D_{E_v/F_v}}$  for every $v \in \mathcal T(L)$;
        \\
        1 & otherwise. 
    \end{cases*}
        \end{align*}
        This is independent of the chosen generator. 
        Then 
        \begin{align*}
            \lvert  \pi_0(\Sh_{\bfK_L}({\bf G}, X)_{\C}) \rvert   = 
            \begin{cases*}
                h(D) & if $n$ is odd; 
                \\
                h(D) \cdot 2^{ \sum_{p}a_{p}(L)+ \lvert \mathcal T(L)\rvert  -\varepsilon(L)}& if $n$ is even.
            \end{cases*}
        \end{align*}
\item[\rm (2)]
        For each integer $N \geq 3$, define 
$\bfK_L(N) \coloneqq  \{ g \in \bfK_L \mid (g-1) \widehat{L} \subseteq N \widehat{L} \}$.  
Then 
    \begin{align*}
       \lvert \pi_0(\Sh_{\bfK_L(N)}(\bfG, X)_{\C}) \rvert=
    \frac{h(D)}{\lvert  \mu_E \rvert}[\nu(\bfK_L) : \nu(\bfK_L(N))]
    \begin{cases*}
       1 & if $n$ is odd; 
       \\
       2^{\sum_{p}a_{p}(L)
       + \lvert \mathcal T(L) \rvert}
       & if $n$ is even.
    \end{cases*}
    \end{align*}
    \end{enumerate}
\end{thm}
\begin{proof}  
(1) We apply formula \eqref{eq:pi_0} to the stabilizer $\bfK_L=\prod_{p} \bfK_{L_p}$. 
Proposition \ref{thm:num} implies that  
\begin{align}\label{eq:ind}
[D(\wh{\Z}) : \nu(\bfK_L)]=
\begin{dcases*}
    1 & if $n$ is odd; 
    \\
   2^{\sum_p a_p(L) +\lvert \mathcal T(L) \rvert} & if $n$ is even.
\end{dcases*}
\end{align}
This proves the odd-rank case. 
Assume 
that $n$  is even. 
Theorem \ref{thm:det} and equality \eqref{eq:-} imply that 
\begin{align*} \mu_E \cap \nu(\bfK_L) 
& = 
\{\zeta \in \mu_E \mid \zeta \in O_{E_v}^{1, \circ} \text{ for every } v \in \mathcal T(L)\} 
\\ 
& = 
\{\zeta \in \mu_E \mid \zeta \equiv 1 \pmod {\mathfrak D_{E_v/F_v}} \text{ for every } v \in \mathcal T(L)\}.
\end{align*}
This subgroup contains  $\mu_E^2$ since every $\zeta \in  \mu_E$ satisfies $\zeta^2=\zeta/\bar{\zeta} \in O_{E_v}^{1, \circ}$. 
Since $\mu_E$ is cyclic of even order, $[\mu_E : \mu_E^2]=2$. 
Thus 
$[ \mu_E : \mu_E \cap \nu(\bfK_L)]=2^{\varepsilon(L)}.$ 

(2) 
 For $g \in \bfK_L(N)$,  
 we have  $\det(g) \in 1+N\widehat{O}_E$ by definition. 
Hence, if $\zeta \in\mu_E\cap\nu(\bfK_L(N))$, then
$\zeta\in 1+N\widehat O_E$.
Since $N\geq3$, \cite[Lemma, p.~207]{mumford:av}
implies that $\zeta=1$.
The assertion now follows from \eqref{eq:pi_0}, \eqref{eq:ind}, and
$
[D(\widehat\Z):\nu(\bfK_L(N))]
=
[D(\widehat\Z):\nu(\bfK_L)]
[\nu(\bfK_L):\nu(\bfK_L(N))].$
\end{proof}
\begin{remark}[Class numbers of CM tori] Using \cite[Theorem~1.1]{GSY}, we have the class number formula for $h(D)$ from~\eqref{torus}
    \begin{align*}
        h(D)
        =h(T^{E,1}) \cdot \begin{dcases*}
           \frac{\prod_p e_p}{[\A^{\times} : \N(T^{E, \Q}(\A)) \cdot \Q^{\times}]} & if $n$ is odd; 
            \\
          1  & if $n$ is even, 
        \end{dcases*}
  \end{align*}
    where $e_p \coloneqq[\Z_p^{\times} : C_p]$ and $C_p \coloneqq \Z_p^{\times} \cap \bigcap_{v \mid p}\N_{E_v/F_v}(O_{E_v}^{\times})$. The class number $h(T^{E,1})$ is given by the Ono-Shyr formula~\cite[Formula (16)]{Shyr}
    \[ h(T^{E,1})=\frac{h(E)}{h(F)2^{t-1}Q_E},\]
    where
    $t$ is the number of finite places of $F$ ramified in $E$, $Q_E \coloneqq [O_E^{\times} : \mu_E O_F^{\times}]$ is the Hasse unit index, and  
     $h(F)$ (resp. $h(E)$) is the class number of 
    $F$ (resp.~$E$).
\end{remark}

\begin{eg}
\label{eg:im}
Assume that $F=\Q$. 
 Let $t$ be the number of primes ramified in $E$. 
In this case,  $T^{E, \Q}=\Res_{E/\Q}\mathbb G_{{\rm m}, E}$ and $Q_E=1$. 
Hence $h(D)=h(E)$ or $2^{1-t} h(E)$ according as $n$ is odd or even. 

We assume further that $L$ is unimodular. 
Let $d_E$ be the discriminant of $E$. 
Then $\mathfrak D_{E/\Q}=\sqrt{d_E} O_E$.
Choose $\alpha=\pm(\sqrt{d_E})^{-1}$ so that
${\rm Im}(\tilde\tau(\alpha))>0$. 
With this choice, the real bilinear form
$(x,y)\mapsto\psi(x,h(i)y)$ is positive definite.
By Remark~\ref{rem:dual},
we have $L^{\vee,\psi}=L^{\vee, \varphi}=L$,  
so $(L,\psi)$ is a self-dual
alternating $\Z$-lattice.
Thus $\Sh_{\bfK_L}(\bfG,X)_{\C}$ parametrizes, in the coarse
moduli sense, principally polarized abelian varieties of dimension
$n$ with a compatible $O_E$-action and the $\bfK_L$-level structure, satisfying the conditions (a) and (b). 
Note that when $E$ is an imaginary quadratic field the Hasse principle for $\bfG$ holds true, so that condition (b) is satisfied automatically. 

For the component calculation, note that every local lattice $(L_p, \varphi_p)$ is unimodular. 
Theorem~\ref{thm:similitude-image} (1) and
Corollary~\ref{cor:modular-similitude} imply that
$a_p(L)=0$ for every $p$ when $n$ is even. 
Moreover, for every $p \in \mathcal T(L)$, the different exponent $\delta_p$ is even by \eqref{eq:T}. 
At an odd ramified prime, $\delta_p=1$, so no such prime belongs to $\mathcal T(L)$. 
If $2$ ramifies in $E$, then $\delta_2=2$ or $3$,
and $\delta_2=2$ precisely when $d_E\equiv4\pmod8$. 
Thus $\mathcal T(L)=\{2\}$ precisely when $n$ is even,
$d_E\equiv4\pmod8$, and $L_2\simeq H(0)^{n/2}$;
otherwise $\mathcal T(L)=\emptyset$. 

Together with Theorem~\ref{thm:con_comp} (2), this gives,  for an integer $N \geq 3$, 
\begin{align*}
& \lvert \pi_0(\Sh_{\bfK_L(N)}({\bf G}, X)_{\C}) \rvert
 \\ 
 = 
& \frac{[\nu(\bfK_L) : \nu(\bfK_L(N))] \,h(E)}{|\mu_E|}
\begin{cases*}
1 & if $n$ is odd;
\\
2^{2-t}
& if $n$ is even,\
$L_2\simeq H(0)^{n/2}$,\  $d_E\equiv4\pmod8$;
\\
2^{1-t} & otherwise.
\end{cases*}
\end{align*} 

If $\mathcal T(L)=\emptyset$, then $\varepsilon(L)=0$.
Suppose now that $\mathcal T(L)=\{2\}$.
In this case $\mathfrak D_{E_2/\Q_2}=2O_{E_2}$.
If $E\neq\Q(i)$, then $\mu_E=\{\pm1\}$:
the other imaginary quadratic field with additional roots
of unity is $\Q(\sqrt{-3})$, in which $2$ is unramified.
Since $-1\equiv1\pmod{2O_{E_2}}$, we obtain
$\varepsilon(L)=0$.
If $E=\Q(i)$, then $\mu_E=\{\pm1,\pm i\}$, and
$i-1$ is a uniformizer of $E_2$.
Thus $i\not\equiv1\pmod{2O_{E_2}}$, giving
$\varepsilon(L)=1$. 

Combining these calculations with 
Theorem~\ref{thm:con_comp}(1)  gives 
\begin{align*}
& \lvert \pi_0(\Sh_{\bfK_L}({\bf G}, X)_{\C}) \rvert
\\
 = 
& \begin{cases}
h(E) \ &   {\text{if $n$ is odd}}; 
\\ 
2^{2-t} \cdot h(E) \ &    {\text{if $n$ is even}}, \  L_{2} \simeq H(0)^{n/2},  \ d_E \equiv 4 \pmod 8, \ E \neq \Q(\sqrt{-1}); 
\\ 
2^{1-t} \cdot h(E)  \ & {\text{otherwise}}.
\end{cases}
\end{align*} 
\end{eg}

\end{document}